\documentclass[11pt,hidelinks]{article}

\usepackage{orcidlink}

\title{Discrete-time weakly self-avoiding walk on $\mathbb{Z}$ \\ has strictly monotone escape speed}

\author{
Yucheng Liu\,\orcidlink{0000-0002-1917-8330}\thanks{Beijing International Center for Mathematical Research,
	Peking University,
	Beijing, China 100871.
	\href{mailto:yliu135@pku.edu.cn}{yliu135@pku.edu.cn}.
	}
}

\date{\vspace{-5ex}} 

\usepackage{amsmath, amssymb, amscd, amsthm, amsfonts}
\usepackage{graphicx} 
\usepackage{hyperref} 

\usepackage{booktabs}
\usepackage{xcolor}
\usepackage{ dsfont, bm}
\usepackage[title]{appendix}
\usepackage{comment}
\usepackage{enumerate}
\usepackage{enumitem}
\usepackage{cite}
\usepackage{theoremref}

\usepackage[textwidth=480pt,textheight=650pt,centering]{geometry} 

\usepackage{tikz}
\tikzset{every picture/.style={line width=0.75pt}}

\theoremstyle{plain}
\newtheorem{theorem}{Theorem}[section]
\newtheorem{lemma}[theorem]{Lemma}

\newtheorem{proposition}[theorem]{Proposition}

\theoremstyle{definition}

\numberwithin{equation}{section}

\newcommand{\D}{\mathrm{d}}

\newcommand{\eps}{\varepsilon}

\newcommand{\N}{\mathbb{N}}
\newcommand{\Z}{\mathbb{Z}}

\newcommand{\R}{\mathbb{R}}

\newcommand{\E}{\mathbb{E}}

\renewcommand{\P}{\mathbb{P}}

\newcommand{\Zd}{{\mathbb Z^d}}

\newcommand{\half}{\frac{1}{2}}

\newcommand{\1}{\mathds{1}}
\newcommand{\nl}{\nonumber \\}

\providecommand{\abs}[1]{\lvert#1\rvert}

\providecommand{\biggabs}[1]{\biggl\lvert#1\biggr\rvert}

\providecommand{\norm}[1]{\lVert#1\rVert}

\newcommand{\stle}{\preccurlyeq}

\newcommand{\lam}{\lambda}

\definecolor{darkmagenta}{rgb}{0.55, 0.0, 0.55}

\newcommand{\const}{\mathrm{const}}

\begin{document}
\maketitle

\begin{abstract}
Weakly self-avoiding walk (WSAW) is a model of random walk trajectories that penalises self-intersections.
For the model on $\Z$, Greven and den Hollander proved in 1993 that the discrete-time WSAW escapes to infinity with an asymptotically deterministic speed, and they conjectured the escape speed to be strictly monotone in the parameter that controls the penalty. 
In 2024, Liu proved this monotonicity conjecture for the continuous-time WSAW, but that proof does not settle the conjecture for the discrete-time model. 
We prove the monotonicity conjecture for discrete-time WSAW,
by applying Liu's stochastic dominance idea to a summed vertex local time observable in the conditional distribution of the edge local time.
\end{abstract}


\section{Introduction and main result}

The weakly self-avoiding walk model is constructed by penalising each self-intersection of a random walk trajectory by a weight $1 - \alpha$, where $\alpha \in (0,1]$.
The model is also known as the self-repellent walk or the Domb--Joyce model for soft polymers \cite{DJ72}.
It interpolates between the $\alpha = 0$ case of simple random walk and the $\alpha = 1$ case of strictly self-avoiding walk.

The model is most studied on the integer lattice $\Zd$.
In dimensions $d > 4$, the weakly self-avoiding walk behaves like the simple random walk \cite{BS85,Slad06,BHK18,Slad22_lace,DP25a,DMPS27},
while in dimension $d=1$, 
the model escapes to infinity linearly in length \cite{GH93},
like the strictly self-avoiding walk (which always goes in one direction).
In 1993, 
Greven and den Hollander \cite{GH93} proved that the one-dimensional weakly self-avoiding walk has an asymptotically deterministic escape speed $\theta^*(\alpha)$, which obeys $\lim_{\alpha \to 0} \theta^*(\alpha) = 0$
and $\lim_{\alpha \to 1} \theta^*(\alpha) = 1$.
They also conjectured $ \theta^*(\alpha) $ to be strictly increasing in $\alpha$;
after all, more repulsion should give a faster escape speed,
but this has remained an open question, to our best knowledge. 

For a related \emph{continuous-time} weakly self-avoiding walk model,
Liu \cite{Liu24} proved in 2024 that it has a strictly increasing escape speed, settling the corresponding conjecture.
But that proof uses the Markovian structure of the vertex local times, 
and it does not extend to the discrete-time setting, for which the Markovian structure is only available in the \emph{edge} local times.
In this paper, 
we prove the monotonicity conjecture for the discrete-time model,
by applying 
Liu's stochastic dominance idea 
to a summed vertex local time observable
in the conditional distribution of the edge local time.

\subsection{The model and main result}

Let $\omega = (\omega_0, \omega_1, \dots)$ denote a simple random walk on $\Z$, and let $P$ denote its probability measure under the initial condition $\omega_0 = 0$.
The \emph{(vertex) local time} of $\omega$ up to time $n$ is defined by $\ell_n(x) = \sum_{i = 0}^n \1\{ \omega_i = x \}$.
By Fubini's theorem,
\begin{equation}
\sum_{x \in \Z}  \ell_n(x)^2 
= \sum_{i,j = 0}^n \1\{ \omega_i = \omega_j \}
= n + 2 \sum_{0 \le i < j \le n} \1\{ \omega_i = \omega_j \}
\end{equation}
can be used to count the number of self-intersections up to time $n$.
Let $\phi(t) = t^2$.
With $g = - \half \log(1-\alpha) $,
the $n$-step weakly self-avoiding walk measure $\P_n^g$ is defined by the Radon--Nikodym derivative
\begin{equation}
\frac{ \D \P_n^g }{ \D P } (\omega_0, \dots, \omega_n)
\propto  \prod_{0 \le i < j \le n }  ( 1 - \alpha \1\{ \omega_i = \omega_j \} )
\propto \exp\Bigl\{ - g \sum_{x\in \Z}  \phi( \ell_n(x) ) \Bigr\} .
\end{equation}

The main result of \cite{GH93} is the following weak law of large numbers. 
A central limit theorem is also known \cite{Koni96,Hofs01}.

\begin{theorem} \label{thm:WLLN}
There exists an analytic function $\theta: (0, \infty) \to (0, 1)$ such that for all $g>0$ and $\eps>0$, 
\begin{equation} 
\lim_{n \to \infty} \P_n^g 
	\biggl(  \biggabs{ \frac{ \abs{ \omega_n } }{n} - \theta(g) } \ge \eps 
	 \biggr) = 0.
\end{equation}
\end{theorem}

The escape speed $\theta(g) = \theta^*(1 - e^{-2g})$ is known to obey 
$\lim_{g\to \infty} \theta(g) = 1$ \cite{GH93} 
and $\theta(g) \sim \const\,g^{1/3}$ as $g\to 0$ \cite{HH95}.
It is conjectured in \cite{GH93} that $\theta(g)$ is strictly increasing in $g$. We prove this conjecture. 

\begin{theorem} \label{thm:main}
We have $\theta'(g) > 0$ for all $g > 0$.
\end{theorem}

\subsection{Strategy of the proof}

\subsubsection{Reduction}
Let $g > 0$, $\nu \in \R$, and recall $\phi(t) = t^2$.
We define the transfer matrix
\begin{equation}\label{eq:def_Q}
[Q(g,\nu)](i,j)=2^{-(i+j-1)}\binom{i+j-2}{i-1}
e^{-g\phi(i+j-1)-\nu(i+j-1)} .
\end{equation}
(This is the matrix $A_{\beta,r}$ of \cite[(3.45)]{GH93}, with $\beta = g$ and $r = -\nu$.)
Acting on $\ell^2(\N)$,
$Q(g,\nu)$ defines a self-adjoint Hilbert--Schmidt operator,
and we write $\lambda(g,\nu)=\norm{ Q(g,\nu) }$ for its leading eigenvalue which is simple.
By \cite[(3.52) and (3.53)]{GH93},
once we define $\nu_c(g)$ as the unique solution to the equation
$\lambda(g, \nu_c(g)) = 1$,
we can identify the escape speed $\theta(g)$ by
\begin{equation}
\frac 1 {\theta(g)}
=  - \lambda_\nu (g, \nu_c(g)) ,
\end{equation}
where $\lam_\nu$ denotes the partial derivative of $\lam$ with respect to $\nu$.
As in \cite[(3.57)]{GH93} or \cite[(4.1)]{Liu24}, we can differentiate this implicitly to get
\begin{equation}
- \frac{ \theta'(g) }{ \theta(g)^2 }
= \Bigl( \frac 1 {\theta(g)} \Bigr)'
= \frac { \lambda_{\nu g} \lam_\nu - \lam_{\nu\nu} \lam_g  } { - \lam_\nu }
	\bigg|_{\nu=\nu_c(g)} ,
\end{equation}
so that our task reduces to showing 
\begin{equation}
L[\lam] 	\big|_{\nu=\nu_c(g)} 
= \lam_{\nu g}\lam_\nu - \lam_{\nu\nu}\lam_g
		\big|_{\nu=\nu_c(g)} 
< 0 .
\end{equation}
(Our operator $L$ follows \cite{Liu24} and is the negative of that of \cite[(3.58)]{GH93}.)

Following Section~4.1 of \cite{Liu24},
we fix $g_0 > 0$, $\nu_0=\nu_c(g_0)$, 
and write $h_0$ for the positive normalised leading eigenfunction of $Q(g_0, \nu_0)$, that is, $h_0$ satisfies $Q(g_0,\nu_0)h_0=h_0$, $h_0 > 0$, and $\norm{ h_0 }_2 = 1$.
Let $\P$ denote the measure of the Markov chain $(I_n)_{n\ge0}$ on $\N$ with transition kernel
\begin{equation} \label{eq:def_K}
K(i,j) = \frac{ Q(g_0, \nu_0) (i,j) h_0(j) } { h_0(i) }
\end{equation}
and initial distribution $h_0(i)^2$.
With
\begin{equation} \label{eq:def_Tn}
T_n=I_n+I_{n+1}-1 ,
\end{equation}
we define
\begin{equation} \label{eq:def_cn}
c_n = \E[T_0] \E[\phi(T_0)T_n] - \E[\phi(T_0)]\E[T_0T_n] ,
\end{equation}
so that \cite[Lemma~4.1]{Liu24} and a straightforward modification of \cite[Lemma~4.2]{Liu24} give
\begin{equation} \label{eq:L_identity}
L[\lam] 	\big|_{g_0, \nu_0}
= \lim_{n\to \infty }  L\bigl[ \langle Q(g,\nu)^n h_0, h_0 \rangle^{1/n}  
	\bigr] 	\big|_{g_0, \nu_0} 
= \lim_{n\to \infty} \frac{ -1}n 
	\sum_{ m, \ell = 0 }^{n-1} c_{|m-\ell|}
= - c_0 - 2 \sum_{n=1}^\infty c_n .
\end{equation}
Our goal, therefore, is to prove $c_0 + 2\sum_{n=1}^\infty c_n > 0$.

\subsubsection{Stochastic dominance}
In Section~4.2 of \cite{Liu24}, a stochastic dominance argument is applied to prove $c_0 > 0$ and $c_n \ge 0$ for all $n$. 
For our discrete-time model, 
it is unclear how to estimate individual $c_n$ with $n\ge 1$, but the first step of the argument still works. 
For real random variables $X,Y$, we write $X \stle Y$ if $X$ is stochastically dominated by $Y$, which means
$\P(X > x) \le \P(Y>x)$ for all $x\in \R$. 

\begin{lemma}\label{lem:c0}
Let $g_0 >0$ and $\nu_0 =\nu_c(g_0)$.
Then $c_0 > 0$.
\end{lemma}

\begin{proof}
By rearranging \eqref{eq:def_cn}, our goal is to show
\begin{equation}
\frac{ \E[\phi(T_0) T_0 ] }{ \E[ \phi(T_0) ] }
> 
\frac{ \E[ T_0^2 ] }{ \E[ T_0 ] } .
\end{equation}
This can be written as $\E Y > \E X$,
where $X$ is the size-biased version of $T_0$
and $Y$ is the $\phi$-biased version of $T_0$.
Since the ratio of their probability mass functions
\begin{equation}
\frac{ \P (Y=t) } { \P(X=t)}
 =\frac{\E[T_0]}{\E[\phi(T_0)]}\frac{\phi(t)}t
\end{equation}
is increasing in $t$, we have $X \stle Y$ and thus $\E X \le \E Y$.
The strict inequality follows from $X$ and $Y$ having different distributions, which is due to $T_0$ being able to take any strictly positive value.
\end{proof}

We will consider the marginal distribution of $I_1$ under the two biased versions of $\P$, one biased by $T_0$ and one biased by $\phi(T_0) = T_0^2$.
The following lemma, proved in Section~\ref{sec:proofs}, allows us to transfer the stochastic dominance in the previous proof to $I_1$. 
Recall a function $h : \N \to [0,\infty)$ of positive numbers is
\emph{log-concave} if
\begin{equation}
h(i+1)^2 \ge h(i) h(i+2)
	\qquad (i\in \N) .
\end{equation}

\begin{lemma} \label{lem:log-concave}
Let $g_0 > 0$ and $\nu_0 = \nu_c(g_0)$.
The leading eigenfunction $h_0$ of $Q(g_0,\nu_0)$ is log-concave. 
\end{lemma}

We now identify an increasing function related to $\sum_n c_n$.
Since $c_n$ is related to the local time $T_n$, we consider a sum of $T_n$'s.
For $n\ge0$, let
\begin{equation} \label{eq:def_fn}
f_n(i)=i + \sum_{\ell=0}^{n-1} \E[ T_\ell | I_0 = i ] 
 	\qquad(i\in \N) .
\end{equation}
The addition of $i$ to the summed local time is to create an observable that behaves well upon increasing $n$. Indeed, by the Markov property and \eqref{eq:def_Tn},
\begin{align} \label{eq:total_Markov}
f_{n+1}(i) - i 
= \sum_{\ell=0}^{n} \E[ T_\ell | I_0 = i ] 
&= \bigl( i +  \E[ I_1 | I_0 = i ] - 1 \bigr)
	+ \sum_{j = 1}^\infty K(i,j) [ f_n(j) - j ]  \nl
&= i - 1 + (Kf_n)(i) ,
\end{align}
so $f_{n+1}(i) = 2i - 1 + (Kf_n)(i)$.

\begin{proposition}\label{prop:f}
Let $g_0 > 0$, $\nu_0 = \nu_c(g_0)$, and $\delta=\min\{1,2\inf_{i\ge1}K(i,1)\} $.
Then $\delta >0 $, and for all $n\ge 0$ and $i \ge 1$, we have 
\begin{equation}
f_n(i + 1) \ge f_n(i) + \delta.
\end{equation}
\end{proposition}

The proof of the proposition will be given in Section~\ref{sec:proofs}.

\begin{proof}[Proof of Theorem~\ref{thm:main}, assuming Lemma~\ref{lem:log-concave} and Proposition~\ref{prop:f}]
Let $g_0 > 0$ and $\nu_0 = \nu_c(g_0)$. 
As discussed above, to prove $\theta'(g_0) > 0$, it suffices to prove $L[\lam] 	|_{g_0, \nu_0} < 0$.
As in the proof of Lemma~\ref{lem:c0},
let $X$ denote the size-biased version of $T_0$,
and let $Y$ denote the $\phi$-biased version of $T_0$.
Then for any $n \ge 1$, we have
\begin{equation}
\E[ \phi(T_0) T_n ]
= \E[\phi(T_0)]  \sum_{t=1}^\infty \P(Y = t)  \E[ T_n | T_0 = t ] ,
\end{equation}
with a similar expression for $\E [ T_0 T_n ] $ in terms of $X$.
By definition \eqref{eq:def_cn} of $c_n$, this gives
\begin{equation} \label{eq:cn_pf}
\frac{ c_n  } { \E[T_0] \E [ \phi(T_0) ] }
= \sum_{t=1}^\infty \P(Y = t) \E[ T_n | T_0 = t ] 
	- \sum_{t=1}^\infty \P(X = t)  \E[ T_n | T_0 = t ] .
\end{equation}
Let  $\delta > 0$ be given by Proposition~\ref{prop:f}.
We claim that, for any $n\ge 1$, the function
\begin{equation} \label{eq:main_claim}
F_n(t) = (1 - \delta) t + 2\sum_{\ell = 1}^{n} \E[ T_\ell | T_0 = t] 
\qquad\text{is increasing in $t \in \N$.}
\end{equation}
Assume this for a moment, then since $X \stle Y$, averaging over $X$ and $Y$ as in \eqref{eq:cn_pf} gives
\begin{equation}
\frac{ (1-\delta) c_0 + 2\sum_{\ell = 1 }^{n} c_\ell  } { \E[T_0] \E [ \phi(T_0) ] }
\ge 0 .
\end{equation}
Sending $n\to\infty$, from \eqref{eq:L_identity} and Lemma~\ref{lem:c0} we get $- L[\lambda] |_{g_0,\nu_0} \ge 
\delta c_0 > 0$, as desired.

It remains to prove \eqref{eq:main_claim}.
Let $\mu_t(\cdot) = \P( I_1 = \cdot \mid T_0 = t)$ denote the conditional distribution of $I_1$ under $\P$.
By definitions of $\P$ and $K$ in \eqref{eq:def_K}, we have
\begin{equation}
\mu_t(j)
\propto   \frac{ h_0(t - j  +1 ) }{ (t - j)! } \frac{ h_0(j) }{ (j-1)! }
\qquad ( 1 \le j \le t) ,
\end{equation}
so $\sum_j j\mu_t(j)=(t+1)/2$ by symmetry.
For $j \le t$, by the log-concavity of $h_0$ (Lemma~\ref{lem:log-concave}),
the ratio
\begin{equation}
\frac{ \mu_{t+1}(j) }{ \mu_t(j) }
\propto \frac {1 }{ t- j + 1 } 
	\frac{h_0(t-j+2)}{h_0(t-j+1)}
\end{equation}
is increasing in $j$.
Since $\mu_{t+1}(t+1) > 0 = \mu_t(t+1)$ also,
we have $\mu_t \stle \mu_{t+1}$ stochastically.
Now, since $f_n(j) - \delta j$ is increasing in $j$ by Proposition~\ref{prop:f},
averaging over $\mu_t$ and $\mu_{t+1}$ gives
\begin{equation} \label{eq:main_pf2}
\sum_{j = 1}^\infty \mu_t(j) [ f_n(j) - \delta j ]
\le 
\sum_{j = 1}^\infty \mu_{t+1}(j) [ f_n(j) - \delta j ] .
\end{equation}
To get $F_n(t)$, we condition on $I_1$, use the Markov property, and use the definition \eqref{eq:def_fn} of $f_n$. This gives
\begin{equation}
F_n(t) = (1-\delta)t 
	+ 2 \sum_{j=1}^\infty \mu_t(j) [f_n(j) - j]
= \delta - 1
	+ 2 \sum_{j=1}^\infty \mu_t(j) [f_n(j) - \delta j] ,
\end{equation}
which is increasing in $t$ by \eqref{eq:main_pf2}. 
This concludes the proof.
\end{proof}

\section{Proofs}
\label{sec:proofs}

In this section, we prove Lemma~\ref{lem:log-concave} and Proposition~\ref{prop:f}.
The proofs use specific features of the quadratic penalty $\phi(t) = t^2$.
Throughout the section, 
we write $\Delta f(j) = f(j+1) - f(j)$ for a function $f$,
and we fix $Q = Q(g_0, \nu_0)$.

If $h \in \ell^2(\N)$ is strictly positive, 
we define a transition kernel and its upper tail by
\begin{equation} \label{eq:def_K^h}
K^h(i,j)=\frac{Q(i,j)h(j)}{(Qh)(i)} ,
\qquad
\overline K^h(i, j) = \sum_{\ell = j+1}^\infty K^h(i, \ell) 
\qquad (i,j\in \N).
\end{equation}
When $h = h_0$ is the leading eigenvector, since $Qh_0 = h_0$, 
we have $K^{h_0} = K$, defined in \eqref{eq:def_K};
we write $\overline K = \overline K^{h_0}$ too.
We will need to compare $K^h$ at neighbouring indices.
By definition,
\begin{align}
\label{eq:K_ratio1}
\frac {K^h(i,j+1)}{ K^h(i,j) }
&= \frac{ Q(i, j+1) }{ Q(i,j) }  \frac{ h(j+1) } { h(j) }
= \frac { (i+j-1) e^{-g_0 \Delta \phi(i+j - 1) } e^{-\nu_0}  }{ 2 j }
	    \frac{ h(j+1) } { h(j) } ,
\\
\label{eq:K_ratio2}
\frac {K^h(i+1,j)}{ K^h(i,j) }
&= \frac {  Q(i+1,j) }  { Q(i,j) }\frac {      (Qh)(i) }{ (Qh)(i+1)   }
= \frac { (i+j-1) e^{-g_0 \Delta \phi(i+j - 1) } e^{-\nu_0}  }{ 2 i }
	   \frac {      (Qh)(i) } { (Qh)(i+1)   } .
\end{align}
For quadratic $\phi$, $\Delta \phi(i+j - 1) = 2 (i+j - 1) + 1
= 2(j-1) + 2i + 1$.

\subsection{Tail estimate}

We need the following summation by parts identity.
By writing,
$K^h(i,j) = \overline K^h(i,j-1) - \overline K^h(i,j)$, we have
\begin{equation} \label{eq:parts}
(K^h f)(i) 
= \sum_{j=1}^\infty K^h(i,j) f(j)
=  f(1)  + \sum_{j=1}^\infty \overline K^h(i,j) \Delta f(j) .
\end{equation}
The following lemma bounds the difference of the upper tail $\overline K^h$ from two initial conditions by the kernel $K^h$ itself. 

\begin{lemma}\label{lem:tail_bdd}
Let $g_0 > 0$, $\nu_0 = \nu_c(g_0)$, and $h \in \ell^2(\N)$ be strictly positive and log-concave. 
Then for any $i \ge 1$ and $j \ge 0$, 
\begin{equation}
-(1-e^{-2g_0 j})
\le \frac{ \overline K^h(i+1,j) - \overline K^h(i, j)  }{ K^h(i,j+1) }
\le \frac{1-e^{-2g_0 j}}{e^{2g_0 i}-1} .
\end{equation}
\end{lemma}

\begin{proof}
Let $q = e^{-2g_0} \in (0,1)$ and fix $i \ge 1$.
For $\theta \in \R$ and $j \ge 0$, define 
\begin{equation}
E_\theta(j)= \overline K^h(i+1,j) - \overline K^h(i, j) +\theta(1-q^j) K^h(i,j+1) ,
\end{equation}
so that our goal is to prove $E_1(j) \ge 0$ and $E_{ -1/ (e^{2g_0 i}-1) }(j) \le 0$.
We will write $E_\theta$ as a double sum
\begin{equation}\label{eq:E_rewrite}
E_\theta(j) = \frac 1 {Z_i} \sum_{ 1 \le \ell_1\le j<\ell_2}
	K^h(i+1,\ell_1)K^h(i+1,\ell_2)
	\bigl [D_\theta(\ell_1)-D_\theta(\ell_2)\bigr ]
\end{equation}
with some constant $Z_i > 0$ and some function $D_\theta(j)$,
and we will prove that $D_\theta(j)$ is decreasing when $\theta=1$ and increasing when $\theta = -1/ (e^{2g_0 i}-1)$; this is sufficient for our goal.

To prove \eqref{eq:E_rewrite}, we will write $E_\theta(j)$ as a telescoping sum.
This is possible because at $j=0$ we have $E_\theta(0) = 0$ due to $\overline K^h(i+1,0) = \overline K^h(i, 0) = 1$.
Also, as $j \to \infty$ we have  $E_\theta(j) \to 0$, since $K^h(i, \cdot)$ is integrable.
By definition of $E_\theta$,
\begin{equation} \label{eq:E_diff}
\Delta E_\theta(j-1)
= - K^h(i+1, j) + K^h (i,j) 
	+ \theta (1- q^j) K^h(i,j+1)  -   \theta (1- q^{j-1}) K^h(i,j) .
\end{equation} 
In view of \eqref{eq:K_ratio2}, we set
\begin{equation}
Z_i = \frac { e^{-2g_0 i - g_0 - \nu_0} } { 2 i }
	   \frac {      (Qh)(i) } { (Qh)(i+1)   } > 0 ,
\end{equation}
so that $K^h(i+1,j) = Z_i (i+j-1) q^{j-1} K^h(i,j)$.
Dividing \eqref{eq:E_diff} by $K^h(i+1,j)$, 
we get
\begin{equation}
\frac{ \Delta E_\theta(j-1) } { K^h(i+1,j) }
= - 1 + \frac { 1 - \theta (1- q^{j-1})      } { Z_i  (i+j-1) q^{j-1} }
	+ \frac{ \theta (1- q^j) K^h(i,j+1) }{ Z_i (i+j-1) q^{j-1} K^h(i,j) } .
\end{equation}
We further multiply by $Z_i$ and use \eqref{eq:K_ratio1} in the last term. 
This gives
\begin{equation} \label{eq:def_D_theta}
\frac{ Z_i \Delta E_\theta(j-1) } { K^h(i+1,j) }
= - Z_i + D_\theta(j) ,
\quad 
D_\theta (j)
= \frac {  1 - \theta (1- q^{j-1})     } { (i+j-1) q^{j-1} }
	+ \frac{ \theta (1- q^j) }{ 2j }  q^{i} e^{-g_0 - \nu_0}
	    \frac{ h(j+1) } { h(j) } .
\end{equation}
Now, since $E_\theta(j)$ vanishes for $j = 0, \infty$,
and since $K^h(i+1, \cdot)$ sums to $1$,
\begin{equation}
0 = Z_i \sum_{j = 1}^\infty  \Delta E_\theta(j-1)
= -Z_i + \sum_{j=1}^\infty K^h(i+1, j) D_\theta(j) .
\end{equation}
We insert this expression of $Z_i$ back into \eqref{eq:def_D_theta}, and then we sum from $j+1$ to $\infty$. This gives
\begin{align}
E_\theta(j) 
&= - \sum_{\ell_2 = j+1}^\infty  \Delta E_\theta (\ell_2 - 1)
= \frac {-1} {Z_i} 
	\sum_{\ell_2 = j+1}^\infty K^h(i+1, \ell_2) 
	\bigl [ - Z_i + D_\theta(\ell_2) \bigr ]  	\nl
&= \frac {1} {Z_i} 
	\sum_{\ell_1 = 1} ^\infty K^h(i+1, \ell_1)
	\sum_{\ell_2 = j+1}^\infty K^h(i+1, \ell_2) 
	\bigl [ D_\theta(\ell_1) - D_\theta(\ell_2) \bigr ] ,
\end{align}
where we used $\sum_{\ell_1 = 1}^\infty K^h(i+1, \ell_1) = 1$ in the last line.
Here, the interchange of sums is valid because $D_\theta$ is bounded, using the log-concavity of $h$.
Since the $\ell_1 \ge j+1$ part of the double sum is $0$ by symmetry, we get the desired \eqref{eq:E_rewrite}.

Finally,
for $\theta=1$ both terms of $D_\theta(j)$ in \eqref{eq:def_D_theta} are decreasing, by
log-concavity of $h$ and monotonicity of $(1-q^j ) /j$.
For $\theta=-1/(e^{2g_0 i}-1)$, 
the second term of $D_\theta(j)$ is increasing since $\theta<0$,
and the first term becomes
\begin{equation}
 \frac{1}{e^{2g_0 i}-1} \frac{e^{2g_0(i+j-1)}-1}{i+j-1},
\end{equation}
which is increasing since $g_0> 0$. 
This concludes the proof.
\end{proof}

\subsection{Log-concavity}

We now prove that the leading eigenfunction $h_0$ of $Q(g_0,\nu_0)$ is log-concave.

\begin{proof}[Proof of Lemma~\ref{lem:log-concave}]
Since we can get a multiple of the leading eigenfunction $h_0$ by iterating the map $h \mapsto Q(g_0,v_0) h$
from the initial condition $h(j)=2^{-j}$, 
it suffices to prove that $Q = Q(g_0,\nu_0)$ preserves log-concavity. 
Let $h \in \ell^2(\N)$ be strictly positive and log-concave.
Our goal is
\begin{equation} \label{eq:Qh_goal}
\frac{(Qh)(i+1)}{(Qh)(i)} 
\ge 
\frac{(Qh)(i+2)}{(Qh)(i+1)}
\qquad (i \ge 1) .
\end{equation}

We start by considering a slightly different expression that can be estimated using Lemma~\ref{lem:tail_bdd}.
By rearranging \eqref{eq:K_ratio2}, we have 
\begin{equation}
i  \frac { (Qh)(i+1)   }  {      (Qh)(i)  }
= \frac { K^h(i,j) F(i+j-1) } {K^h(i+1,j) } ,
\qquad 
F(t) = \frac{t}{2}e^{-g_0 \Delta \phi(t) -\nu_0} .
\end{equation}
Multiplying by $K^h(i+1,j)$, summing over $j$, 
and using $\sum_{j=1}^\infty K^h(i+1, j) = 1 $ then give
\begin{equation} \label{eq:Ridentity}
i  \frac { (Qh)(i+1)   }  {      (Qh)(i)  }
= \sum_{j=1}^\infty K^h(i,j) F(i+j-1) 
= F(i) + \sum_{j=1}^\infty \overline K^h(i,j) \Delta F(i+j-1) ,
\end{equation}
where the last equality is summation by parts \eqref{eq:parts}.
We take the difference of this with $i$ and $i+1$.
Shifting the $j$ index for the $i+1$ sum by $1$, we get
\begin{align}
\mathcal D&:=
(i+1)\frac{(Qh)(i+2)}{(Qh)(i+1)}
	-i\frac{(Qh)(i+1)}{(Qh)(i)} \nl
&= \Delta F(i) 
	+ \biggl( \sum_{j=1}^\infty 
		\bigl[ \overline K^h(i+1, j-1) - \overline K^h(i,j) \bigr] 
		\Delta F(i+j-1) 		\biggr)
	- \overline K^h(i+1, 0) \Delta F(i) 	\nl
&=  \sum_{j=1}^\infty 
		\bigl[ \overline K^h(i+1, j-1) - \overline K^h(i,j - 1 ) + K^h(i,j) \bigr] 
		\Delta F(i+j-1) 	 \nl
&= \sum_{j=1}^\infty 
		[ r_j K^h(i,j) ]
		\Delta F(i+j-1) 	,
\end{align}
where the last equality defines the coefficients $r_j$.
By Lemma~\ref{lem:tail_bdd}, it obeys
\begin{equation}\label{eq:rj-bounds}
0 < 1 - ( 1 - e^{-2g_0 (j-1)} )
\le r_j
\le 1+ \frac{1-e^{-2g_0 (j-1)}}{e^{2g_0 i}-1} 
\le \frac{ i+j-1} i ,
\end{equation}
where the last inequality is from
$1-e^{-x}\le x$ and $e^x-1\ge x$ for $x\ge0$.
For $\Delta F$, we set $q = e^{-2g_0}$ and use the explicit $\phi(t) = t^2$ to get
\begin{equation}
\Delta F(t) 
= F(t+1) - F(t)
=  \frac{e^{-g_0 - \nu_0} } {2} 	\bigl( (t+1) q^{t+1} - t q^t \bigr) 
= - \frac{e^{-g_0 - \nu_0} } {2}  q^t	[ t - (t+1) q ] .
\end{equation}
This gives
\begin{equation} \label{eq:D_pf}
\mathcal D
=-\frac{e^{-g_0-\nu_0}}2\sum_{j=1}^\infty q^{i+j-1}r_jK^h(i,j)
\bigl[(i+j-1)-(i+j)q\bigr].
\end{equation}

To conclude, we use \eqref{eq:Ridentity}, the explicit $F$, and \eqref{eq:D_pf} to compute
\begin{align}
&(i+1)\biggl(\frac{(Qh)(i+1)}{(Qh)(i)}  -\frac{(Qh)(i+2)}{(Qh)(i+1)}\biggr)
= \frac{(Qh)(i+1)}{(Qh)(i)} - \mathcal D 		\nl
&=\frac{e^{-g_0-\nu_0}}2  \biggl( \sum_{j=1}^\infty 
	\frac {i+j-1} i  q^{i+j-1}  K^h(i,j)  \biggr)
	- \mathcal D \nl
&= \frac{e^{-g_0-\nu_0}}2 \sum_{j=1}^\infty q^{i+j-1}K^h(i,j)
\biggl[\frac{i+j-1}{i}-r_j+(i+j) (1-q)r_j\biggr] .
\end{align}
This is strictly positive by the two bounds of $r_j$ in \eqref{eq:rj-bounds},
so we obtain the desired \eqref{eq:Qh_goal}.
\end{proof}

\subsection{Proof of Proposition~\ref{prop:f}}

We begin from a consequence of log-concavity.

\begin{lemma}\label{lem:delta}
Let $g_0 > 0$, $\nu_0 = \nu_c(g_0)$, and $h \in \ell^2(\N)$ be strictly positive and log-concave. Then 
\begin{equation}
\lim_{i \to \infty} K^h(i,1) =1 .
\end{equation}
\end{lemma}

\begin{proof}
By \eqref{eq:K_ratio1} and the log-concavity of $h$, we have 
\begin{equation}
\frac {K^h(i,j+1)}{ K^h(i,j) }
\le \frac { (i+j-1) e^{-g_0 \Delta \phi(i+j - 1) } e^{-\nu_0}  }{ 2 j }
	    \frac{ h(2) } { h(1) } 
\end{equation}
for all $j\ge 1$. 
Since $t e^{-g_0 \Delta \phi(t)} = t e^{-g_0(2t+1)} \to 0$ as $t \to \infty$.
For any $\eps > 0$, we can take $i_0$ sufficiently large so that
\begin{equation}
K^h(i, j+1) \le \eps K^h(i, j)
\qquad (i \ge i_0,\ j \ge 1) .
\end{equation}
In this case, we get
\begin{equation}
1 = \sum_{j =1}^\infty K^h(i,j)
\le  \sum_{j=1}^\infty  \eps^{j-1} K^h(i,1) 
= \frac 1 {1-\eps} K^h(i,1) ,
\end{equation}
so $K^h(i,1) \ge 1 - \eps$ for all $i \ge i_0$.
Since $K^h(i,1) \le 1 $ by definition, this establishes the limit.
\end{proof}

\begin{proof}[Proof of Proposition~\ref{prop:f}]
Recall $K = K^{h_0}$ is evaluated at the leading eigenfunction $h_0$, which is log-concave by Lemma~\ref{lem:log-concave}.
We use an induction on $n \ge 0$ to prove
\begin{equation} \label{eq:f_induct}
\min\{ 1, 2 K(i,1) \} 
\le \Delta f_n(i) 
\le \frac 2 {1-e^{-2g_0 i} }
	\qquad (i\in \N). 
\end{equation}
This is sufficient, because we can then take 
$\delta=\min\{1,2\inf_{i\ge1}K(i,1)\}$, which is positive by Lemma~\ref{lem:delta}.
For the base case of the induction, 
we have $f_0(i) = i$ by definition \eqref{eq:def_fn},
so $\Delta f_0(i) = 1$ trivially obeys \eqref{eq:f_induct}.

To advance the induction, assume \eqref{eq:f_induct} at some $n$. 
Recall $f_{n+1}(i) = 2i - 1 + (Kf_n)(i)$ from \eqref{eq:total_Markov}.
Using summation by parts \eqref{eq:parts}, taking a difference gives
\begin{equation}
\Delta f_{n+1}(i) 
= 2 + \sum_{j=1}^\infty
	[ \overline K(i+1,j) - \overline K(i,j) ] \Delta f_n(j) .
\end{equation}
Now, using \eqref{eq:f_induct} and the lower bound of Lemma~\ref{lem:tail_bdd},
\begin{equation}
\Delta f_{n+1}(i)
\ge 2 - \sum_{j=1}^\infty  (1 - e^{-2g_0 j}) K(i, j+1)
		\frac 2 {1-e^{-2g_0j} }
= 2 K(i, 1) .
\end{equation}
And, using \eqref{eq:f_induct} and the upper bound of Lemma~\ref{lem:tail_bdd},
\begin{equation}
\Delta f_{n+1}(i)
\le 2 + \sum_{j=1}^\infty \frac 2 { e^{2g_0i} - 1}  K(i, j+1)
\le 2 + \frac{2}{e^{2g_0i}-1}
= \frac{2}{1-e^{-2g_0i}} .
\end{equation}
This establishes \eqref{eq:f_induct} at $n+1$ and completes the induction.
\end{proof}

\section*{Acknowledgements}
The work of YL was supported in part by the National Natural Science Foundation of China (Grant Nos.~12595284 and 12231002)
and the New Cornerstone Science Foundation (Grant No.~NCI202501).

\section*{Statement on AI use}
During a conversation in which YL proposed a different route,
GPT-6.3 Astra found an undressed version of the main argument (a different form of Proposition~\ref{prop:f} and the proof of Lemma~\ref{lem:log-concave}).
DeepSeek-V4.1-Flash was used to help understand the argument and prepare the first draft of the proofs.

\end{document}